\documentclass[12pt,a4paper]{amsart}

\usepackage[abbrev]{amsrefs}
\usepackage{amssymb}

\theoremstyle{plain}
  \newtheorem{thm}{Theorem}[section]
  \newtheorem{lem}[thm]{Lemma}
  
  \newtheorem{cor}[thm]{Corollary}
  \newtheorem{prop}[thm]{Proposition}

  \newtheorem*{mthm*}{Main Theorem}

\theoremstyle{definition}
  \newtheorem{defn}[thm]{Definition}

\theoremstyle{remark}
  \newtheorem{rem}[thm]{Remark}

  \newtheorem*{ack}{Acknowledgment}

\numberwithin{equation}{section}

\newcommand{\cM}{\mathcal{M}}

\DeclareMathOperator{\supp}{supp}

\DeclareMathOperator{\divv}{div}
\DeclareMathOperator{\Capa}{Cap}

\newcommand{\R}{\mathbb{R}}
\newcommand{\Z}{\mathbb{Z}}

\makeatletter
\@namedef{subjclassname@2020}{
\textup{2020} Mathematics Subject Classification}
\makeatother

\begin{document}

\title{Boundary criterion in measured coarse geometry}
\thanks{This work was supported by JSPS KAKENHI Grant Numbers 24K06729 and 24K06714.}
\author{Takayuki Okuda}
\address{(T. Okuda) Graduate School of Advanced Science and Engineering, Hiroshima University, 1-3-1 Kagamiyama, Higashi-Hiroshima City, Hiroshima, 739-8526, Japan}
\email{okudatak@hiroshima-u.ac.jp}
\author{Takashi Shioya}
\address{(T. Shioya) Mathematical Institute, Tohoku University, Sendai 980-8578, Japan}
\email{shioya@math.tohoku.ac.jp}
\date{\today}
\subjclass[2020]{53C23, 51F30, 49Q22}
\keywords{metric measure space, coarse geometry, weighted $\ell^\infty$ homology, controlled coarse homology, weighted amenability}

\begin{abstract}
We establish a weighted analogue of the Block--Weinberger--Whyte boundary criterion for uniformly finite homology.
We consider discrete metric measure spaces with bounded geometry whose point masses are uniformly comparable at bounded distance.
We characterize boundaries of weighted $0$-chains by an inequality involving finite subsets and the measures of their metric boundaries. Our proof uses a capacitated flow criterion from network flow theory. As applications, we recover a homological characterization of weighted non-amenability and obtain a boundary criterion for the fundamental class in the controlled coarse homology introduced by Nowak--\v{S}pakula.
\end{abstract}
\maketitle

\section{Introduction}

In our previous paper \cite{OS:cgmm}, we developed a theory of coarse
geometry for mm-spaces.  An \emph{mm-space} is a complete separable
metric space equipped with a Borel measure that has full support and
is finite on every bounded Borel set.  For an mm-space $X$, we denote its metric and measure by $d_X$ and $\mu_X$, respectively.  In \cite{OS:cgmm}, we introduced the notion of measured coarse equivalence between mm-spaces and defined  weighted $\ell^\infty$ homology $H^{(\infty)}_n(X)$, a measured coarse invariant generalizing the uniformly finite homology introduced by Block and Weinberger \cite{BW}.
In our theory, BGR discrete mm-spaces play an important role.
A BGR discrete mm-space is a discrete mm-space with bounded geometry
such that the measures of points at uniformly bounded distance are
uniformly comparable (see Definition~\ref{defn:BGR}).
Every large-scale doubling mm-space $X$ admits a BGR discretization $\Gamma$ that is measured coarsely equivalent to $X$.
The weighted $\ell^\infty$ homology $H^{(\infty)}_n(X)$ is defined as $H^{(\infty)}_n(\Gamma)$.
We denote by $\{(C^{(\infty)}_n(\Gamma),\partial)\}_{n\in\Z}$ the corresponding chain complex (see Definitions \ref{defn:chain-complex} and \ref{defn:bdy-op}).

Whyte \cite{W:ame}*{Theorem 7.6} proved a criterion for determining
whether a given $0$-cycle is a boundary in uniformly finite homology.
As noted there, Block and Weinberger had independently obtained the
same criterion by a different, unpublished argument. We refer to this
result as the Block--Weinberger--Whyte boundary criterion.
The purpose of this paper is to establish a weighted analogue of this
criterion.
Our main theorem is stated as follows.

\begin{mthm*}[Boundary Criterion Theorem]
Let $\Gamma$ be a BGR discrete mm-space and let $c\in C^{(\infty)}_0(\Gamma)$.
Then the following conditions are equivalent.
\begin{enumerate}
\item
$[c]=0$ in $H^{(\infty)}_0(\Gamma)$.
\item
There exist constants $r,C>0$ such that
\[
|c(F)|
\le
C\mu_\Gamma(\partial_r F)
\]
for every finite set $F\subset\Gamma$,
where $\partial_r F := B_r(F) \cap B_r(F^c)$ and $B_r(A)$ is the closed $r$-neighborhood of $A$.
\end{enumerate}
\end{mthm*}

The argument used in \cite{W:ame} does not directly extend to the weighted setting. Instead, we prove the theorem using a capacitated flow criterion from network flow theory.

As a first application of the Boundary Criterion Theorem, we recover the equivalence between the vanishing of zeroth weighted $\ell^\infty$ homology and weighted non-amenability. This equivalence was previously proved by a different method in \cite{OS:cgmm}.

As a second application, we consider controlled coarse homology. Nowak and \v{S}pakula \cite{NS:cont} established an equivalence between the vanishing of the fundamental class in the zeroth controlled coarse homology and an associated isoperimetric inequality. We obtain this result, as well as a slight generalization of it, as a direct consequence of the Boundary Criterion Theorem.  Thus, the Boundary Criterion Theorem provides a unified framework encompassing these two results concerning weighted amenability and controlled coarse homology.

The paper is organized as follows.
In Section~\ref{sec:prelim}, we recall the necessary definitions concerning BGR discrete mm-spaces and weighted $\ell^\infty$ homology.
In Section~\ref{sec:flow}, we establish the flow criterion used in the proof. Section~\ref{sec:bdy} is devoted to the proof of the Boundary Criterion Theorem.
Finally, in Section~\ref{sec:app}, we discuss its applications to weighted amenability and controlled coarse homology.

\begin{ack}
The authors used AI in preparing this manuscript. All mathematical content was independently checked by the authors, who take full responsibility for the final version.
\end{ack}

\section{Preliminaries} \label{sec:prelim}

For a measure $\mu$, we write $\mu(x):=\mu(\{x\})$.

\begin{defn}[BGR discrete mm-space] \label{defn:BGR}
Let $\Gamma$ be a discrete mm-space.
We say that $\Gamma$ satisfies \emph{condition BGR} if
both Conditions BG and BR below are satisfied.

\emph{Condition BG} (bounded geometry):
For every $r > 0$,
\[
\sup_{x \in \Gamma} \# B_r(x) < \infty,
\]
where $\# B_r(x)$ is the number of points in the closed $r$-ball $B_r(x)$ of $x$.

\emph{Condition BR} (bounded ratio):
For every $r > 0$, there exists $C_r\ge1$ such that
\[
\mu_\Gamma(x) \le C_r \mu_\Gamma(y)
\]
for all $x,y \in \Gamma$ with $d_\Gamma(x,y) \le r$.

We call a discrete mm-space satisfying condition BGR a \emph{BGR discrete mm-space}.
\end{defn}

Let $X$ be a metric space.
A Borel measure on $X$ is said to be \emph{boundedly finite} if it is finite on every bounded Borel set.
We call $\nu$ a \emph{boundedly finite signed measure} on $X$ if $\nu = \sigma - \tau$ for some boundedly finite Borel measures $\sigma$ and $\tau$.
Denote by $\cM(X)$ the set of all boundedly finite signed measures on $X$.
Note that a boundedly finite signed measure need not be a signed measure in the ordinary sense. 

Let $\Gamma$ be a discrete mm-space satisfying condition BG.
Then, $\nu$ is a boundedly finite signed measure on $\Gamma$ if and only if $\nu = f\lambda$ for a function $f : \Gamma \to \R$, where $\lambda$ is the counting measure on $\Gamma$.

For an integer $n \ge 0$, we equip the product space $\Gamma^{n+1}$ with the $\ell^\infty$ product metric.
Then $\Gamma^{n+1}$ satisfies condition BG.

We also equip $\Gamma^{n+1}$ with the measure defined by
\begin{equation} \label{eq:mu-Gamma-prod}
\mu_{\Gamma^{n+1}} := \sum_{(x_0,\dots,x_n) \in \Gamma^{n+1}} (\mu_\Gamma(x_0) \cdots \mu_\Gamma(x_n))^{\frac1{n+1}} \delta_{(x_0,\dots,x_n)}.
\end{equation}
Note that the exponent $\frac{1}{n+1}$ is crucial for the compatibility of the boundary operator.
Let $\ell^\infty(\Gamma^{n+1})$ denote the Banach space of bounded functions on $\Gamma^{n+1}$.

\begin{defn}[$C^{(\infty)}_n(\Gamma)$] \label{defn:chain-complex}
For an integer $n \ge 0$, let $C^{(\infty)}_n(\Gamma)$ denote the set of all $\nu \in \cM(\Gamma^{n+1})$ satisfying the following conditions \textup{($\Delta$)} and \textup{($\ell^\infty$)}.
\begin{align*}
\tag{$\Delta$}
&\sup_{(x_0,\dots,x_n) \in \supp \nu} \max_{i,j=0,\dots,n} d_\Gamma(x_i,x_j) < \infty.\\
\tag{$\ell^\infty$}
&\frac{d\nu}{d\mu_{\Gamma^{n+1}}} \in \ell^\infty(\Gamma^{n+1}).
\end{align*}
For $n < 0$, we define $C^{(\infty)}_n(\Gamma) := 0$.
\end{defn}

\begin{defn}[Boundary operator] \label{defn:bdy-op}
For $n \ge 1$, the \emph{boundary operator}\\
$\partial : C^{(\infty)}_n(\Gamma) \to \cM(\Gamma^n)$ is defined by
\[
\partial\nu := \sum_{i=0}^n (-1)^i (p_{\hat{i}})_\bullet\nu,
\]
where $p_{\hat{i}} : \Gamma^{n+1} \to \Gamma^n$, $i=0,\dots,n$, are the projections defined by
\[
p_{\hat{i}}(x_0,\dots,x_n) := (x_0, \dots,\hat{x}_i,\dots,x_n),
\]
and where $(p_{\hat{i}})_\bullet\nu$ is the push-forward measure of $\nu$ by $p_{\hat{i}}$.
Define $\partial : C^{(\infty)}_n(\Gamma) \to 0$ for $n \le 0$.
\end{defn}

For a BGR discrete mm-space $\Gamma$, we proved in \cite{OS:cgmm} that $\partial C^{(\infty)}_n(\Gamma) \subset C^{(\infty)}_{n-1}(\Gamma)$ and $\{(C^{(\infty)}_n(\Gamma),\partial)\}_{n\in\Z}$ is a chain complex.  The \emph{weighted $\ell^\infty$ homology $H^{(\infty)}_n(\Gamma)$} is defined by this chain complex.

\section{Flow Criterion} \label{sec:flow}

Let $(V,E)$ be a locally finite directed multigraph.
For each edge $e \in E$, we denote its initial and terminal vertices by $e^-$ and $e^+$, respectively.  For a function $q : E \to \R$, define
\[
\divv q(x) :=
\sum_{\substack{e \in E\\ e^+ = x}} q(e)
- \sum_{\substack{e \in E\\ e^- = x}} q(e).
\]

The following form of the feasible transshipment theorem follows immediately from \cite{Sch:combopt}*{Corollary 11.2f}.

\begin{thm}[Feasible transshipment criterion]
\label{thm:feasible-transshipment}
Let $D=(V,A)$ be a finite directed multigraph.
Let $u : A \to [0,\infty)$ and $a : V \to \R$ satisfy
\[
\sum_{x\in V}a(x)=0.
\]
For a set $F\subset V$, let
\begin{align*}
\delta_D^-(F) &:= \{\alpha\in A:\alpha^-\notin F,\ \alpha^+\in F\},\\
\delta_D^+(F) &:= \{\alpha\in A:\alpha^-\in F,\ \alpha^+\notin F\}.
\end{align*}
For a set $\mathcal A\subset A$, put
\[
u(\mathcal A)
:=
\sum_{\alpha\in\mathcal A}u(\alpha).
\]
Then the following conditions are equivalent.
\begin{enumerate}
\item
There exists a function $f:A\to[0,\infty)$ such that
\[
0\le f(\alpha)\le u(\alpha)
\qquad\text{and}\qquad
\divv f(x)=a(x)
\]
for every $\alpha\in A$ and $x\in V$.

\item
For every set $F\subset V$,
\[
-u\bigl(\delta_D^+(F)\bigr)
\le
\sum_{x\in F}a(x)
\le
u\bigl(\delta_D^-(F)\bigr).
\]
\end{enumerate}
\end{thm}

\begin{lem}[Finite capacitated flow criterion]
\label{lem:finite-capacitated-flow}
Let $G=(V,E)$ be a finite loopless directed multigraph.
Let $\kappa : E \to [0,\infty)$ and $a : V \to \R$ be functions such that
\[
\sum_{x\in V} a(x) = 0.
\]
Then the following conditions are equivalent.
\begin{enumerate}
\item
There exists a function $q:E\to\mathbb R$ such that
\[
|q(e)|\le\kappa(e) \qquad \text{and} \qquad \divv q(x) = a(x)
\]
for every $e \in E$ and $x \in V$.

\item
For every set $F\subset V$,
\[
\left|
\sum_{x\in F}a(x)
\right|
\le
\sum_{e\in\delta_G F}\kappa(e),
\]
where
$\delta_G F :=
\{\,e\in E \mid \text{$e$ has exactly one endpoint in $F$}\,\}$.
\end{enumerate}
\end{lem}

\begin{proof}
Suppose first that (1) holds, and let $F\subset V$. Summing the
divergence equations over $F$, the contributions of all edges having
both endpoints in $F$ cancel. Hence
\[
\sum_{x\in F}a(x)
=
\sum_{\substack{e\in\delta_G F\\ e^+\in F}}q(e)
-
\sum_{\substack{e\in\delta_G F\\ e^-\in F}}q(e).
\]
It follows that
\[
\left|
\sum_{x\in F}a(x)
\right|
\le
\sum_{e\in\delta_G F}|q(e)|
\le
\sum_{e\in\delta_G F}\kappa(e).
\]
Thus, (2) holds.

Conversely, suppose that (2) holds.
Let $D=(V,A)$ be the directed multigraph obtained by replacing each
edge $e\in E$ with the two oppositely directed edges
$\alpha_e : e^- \longrightarrow e^+$ and
$\overline{\alpha}_e : e^+ \longrightarrow e^-$.
Define a capacity function $u : A \to [0,\infty)$ by
\[
u(\alpha_e)=u(\overline{\alpha}_e):=\kappa(e),
\qquad e\in E.
\]

Let $F\subset V$. For every edge $e\in\delta_G F$, exactly one of
the edges $\alpha_e$ and $\overline{\alpha}_e$ enters $F$, while the
other leaves $F$. Conversely, every edge entering or leaving $F$ is
associated with a unique edge of $\delta_G F$. Consequently,
\begin{equation}
\label{eq:symmetric-directed-cut}
u\bigl(\delta_D^-(F)\bigr)
=
u\bigl(\delta_D^+(F)\bigr)
=
\sum_{e\in\delta_G F}\kappa(e).
\end{equation}
Condition (2) and \eqref{eq:symmetric-directed-cut} therefore imply
\[
-u\bigl(\delta_D^+(F)\bigr)
\le
\sum_{x\in F}a(x)
\le
u\bigl(\delta_D^-(F)\bigr)
\]
for every set $F\subset V$.

By Theorem~\ref{thm:feasible-transshipment}, there exists a function
$f : A \to [0,\infty)$ such that
\[
0\le f(\alpha)\le u(\alpha) \qquad\text{and}\qquad \divv f(x)=a(x)
\]
for every $\alpha\in A$ and $x\in V$.
Define
\[
q(e) := f(\alpha_e)-f(\overline{\alpha}_e), \qquad e\in E.
\]
Since $0\le f(\alpha_e),f(\overline{\alpha}_e)\le\kappa(e)$,
we have $|q(e)|\le\kappa(e)$ for every $e\in E$.

It remains to verify the divergence equation. Fix $e\in E$. The
contribution of the pair
$\alpha_e:e^-\longrightarrow e^+$,
$\overline{\alpha}_e:e^+\longrightarrow e^-$
to the divergence of $f$ at $e^+$ is
\[
f(\alpha_e)-f(\overline{\alpha}_e)
=
q(e),
\]
whereas its contribution at $e^-$ is
\[
f(\overline{\alpha}_e)-f(\alpha_e)
=
-q(e).
\]
These are exactly the contributions of $e$ to
$\divv q(e^+)$ and $\divv q(e^-)$,
respectively. Summing over all edges incident to a vertex $x\in V$,
we obtain
\[
\divv q(x)
=
\divv f(x)
=
a(x).
\]
Thus, $q$ satisfies condition~(1), and the proof is complete.
\end{proof}

The following is an extension of Lemma \ref{lem:finite-capacitated-flow} to a locally finite, possibly infinite graph.

\begin{lem}[Infinite capacitated flow criterion]
\label{lem:infinite-capacitated-flow}
Let $G=(V,E)$ be a locally finite loopless directed multigraph.
Let $\kappa : E \to [0,\infty)$ and $a : V\to \R$ be functions.
Then the following conditions are equivalent.
\begin{enumerate}
\item
There exists a function $q:E\to\mathbb R$ such that
\[
|q(e)|\le\kappa(e) \qquad\text{and}\qquad
\divv q(x)=a(x)
\]
for every $e\in E$ and $x\in V$.

\item
For every finite set $F\subset V$,
\[
\left|
\sum_{x\in F}a(x)
\right|
\le
\sum_{e\in\delta_G F}\kappa(e),
\]
where $\delta_G F$ is as in Lemma \ref{lem:finite-capacitated-flow}.
\end{enumerate}
\end{lem}

\begin{proof}
Suppose first that condition~(1) holds, and let $F\subset V$ be
finite. Summing the divergence equations over $F$, the contributions
of all edges having both endpoints in $F$ cancel. Hence
\[
\sum_{x\in F}a(x)
=
\sum_{\substack{e\in\delta_G F\\ e^+\in F}}q(e)
-
\sum_{\substack{e\in\delta_G F\\ e^-\in F}}q(e).
\]
It follows that
\[
\left|
\sum_{x\in F}a(x)
\right|
\le
\sum_{e\in\delta_G F}|q(e)|
\le
\sum_{e\in\delta_G F}\kappa(e).
\]
Thus, condition~(2) holds.

Conversely, suppose that condition~(2) holds.
If $V$ is finite, then condition~(2) applied to $F=V$ yields
$\sum_{x\in V}a(x)=0$.
Therefore, the assertion follows from
Lemma~\ref{lem:finite-capacitated-flow}.
Thus, we may assume that $V$ is infinite.
For a finite set $S\subset V$, let
\[
E(S) :=
\{\,e\in E\mid \text{$e$ has at least one endpoint in $S$}\,\}.
\]
Since $G$ is locally finite, $E(S)$ is finite.

Let $G_S=(V_S,E_S)$ be the finite loopless directed multigraph
obtained by contracting $V\setminus S$ to a single vertex
$\ast_S$, deleting the loops created by the contraction, and retaining
all multiple edges.
Thus, $V_S=S\sqcup\{\ast_S\}$,
and there is a natural bijection $\pi_S : E(S) \to E_S$.
Each edge $\pi_S(e)$ inherits the orientation of the corresponding edge $e$.
Define, for $e\in E(S)$ and $x\in S$,
\begin{align*}
&\kappa_S(\pi_S(e)) := \kappa(e)\\
& a_S(x) := a(x), \qquad
a_S(\ast_S) := -\sum_{x\in S}a(x).
\end{align*}
Then
\[
\sum_{x\in V_S}a_S(x)=0.
\]

We claim that, for every set $A\subset V_S$,
\[
\left|
\sum_{x\in A}a_S(x)
\right|
\le
\sum_{\eta\in\delta_{G_S}A}\kappa_S(\eta).
\]
If $\ast_S\notin A$, then $A\subset S$, and the assertion follows
directly from condition~(2), since the edges of $\delta_{G_S}A$
correspond bijectively to the edges of $\delta_G A$.

If $\ast_S\in A$, put $B:=V_S\setminus A$.
Then $B\subset S$, and
\[
\sum_{x\in A}a_S(x) = -\sum_{x\in B}a_S(x) = -\sum_{x\in B}a(x).
\]
Moreover, $\delta_{G_S}A=\delta_{G_S}B$,
and these edges correspond bijectively to the edges of $\delta_G B$.
The claim again follows from condition~(2).

By Lemma~\ref{lem:finite-capacitated-flow}, there exists a function
$\overline q_S:E_S \to \R$ such that
$|\overline q_S(\eta)| \le \kappa_S(\eta)$ for every $\eta\in E_S$ and
$\divv\overline q_S(x) = a_S(x)$ for every $x\in V_S$.
Define
\[
q_S(e) :=
\begin{cases}
\overline q_S(\pi_S(e)) &\text{if $e\in E(S)$},\\
0 &\text{if $e \in E \setminus E(S)$}.
\end{cases}
\]
Then $|q_S(e)| \le \kappa(e)$ for every $e\in E$, and
$\divv q_S(x)=a(x)$ for every $x\in S$.
Now consider the compact space
\[
K := \prod_{e\in E}[-\kappa(e),\kappa(e)]
\]
with the product topology. For each $x\in V$, define
\[
K_x
:=
\{\,q\in K\mid \divv q(x)=a(x)\,\}.
\]
Since $G$ is locally finite, $\divv q(x)$ depends on only finitely many
coordinates of $q$. Hence $K_x$ is closed in $K$.

The family $\{K_x\}_{x\in V}$ has the finite intersection property.
Indeed, for every finite set $S\subset V$, the function $q_S$
constructed above belongs to $\bigcap_{x\in S}K_x$.
By Tychonoff's theorem, $K$ is compact, and therefore
$\bigcap_{x\in V}K_x\ne\varnothing$.
Any $q\in\bigcap_{x\in V}K_x$ satisfies
$|q(e)|\le\kappa(e)$ for every $e\in E$ and
$\divv q(x)=a(x)$ for every $x\in V$.
Thus, condition~(1) holds.
\end{proof}

\section{Boundary Criterion} \label{sec:bdy}

\begin{defn}
Let $\Gamma$ be a discrete mm-space satisfying condition BG.
For $r>0$ and a finite set $F\subset\Gamma$, define the
\emph{$r$-capacity} of $F$ by
\[
\Capa^{\mu_\Gamma}_r(F)
:=
\sum_{\substack{x\in F,\ y\in\Gamma\setminus F\\
d_\Gamma(x,y)\le r}}
\sqrt{\mu_\Gamma(x)\mu_\Gamma(y)}.
\]
\end{defn}

\begin{thm}[Boundary--capacity criterion]
\label{thm:bdy-cap}
Let $\Gamma$ be a discrete mm-space satisfying condition {\rm BG}, and
let $c\in C^{(\infty)}_0(\Gamma)$.
Then the following conditions are equivalent.
\begin{enumerate}
\item
There exists $b\in C^{(\infty)}_1(\Gamma)$ such that $\partial b=c$.

\item
There exist constants $r,C>0$ such that
\[
|c(F)| \le
C\Capa^{\mu_\Gamma}_r(F)
\]
for every finite set $F\subset\Gamma$.
\end{enumerate}
\end{thm}

\begin{proof}
Suppose first that $c=\partial b$ for some $b\in C^{(\infty)}_1(\Gamma)$. 
Choose $r>0$ such that
\[
\supp b\subset
\{(x,y)\in\Gamma^2\mid d_\Gamma(x,y)\le r\},
\]
and put
\[
M := \left\| \frac{db}{d\mu_{\Gamma^2}} \right\|_\infty,
\]
where $\|\cdot\|_\infty$ is the $\ell^\infty$ norm.
Since $\mu_{\Gamma^2}(x,y) =
\sqrt{\mu_\Gamma(x)\mu_\Gamma(y)}$,
\[
|b(x,y)| \le M\sqrt{\mu_\Gamma(x)\mu_\Gamma(y)}
\]
for every $x,y\in\Gamma$.
Let $F\subset\Gamma$ be a finite set. Since
$c = \partial b= (p_{\hat{0}})_\bullet b-(p_{\hat{1}})_\bullet b$,
we have
\[
c(F) = \sum_{x\in F}
\left(
\sum_{y\in\Gamma}b(y,x) - \sum_{y\in\Gamma}b(x,y)
\right).
\]
All the sums are finite because $F$ is finite, $b$ satisfies condition ($\Delta$), and $\Gamma$ satisfies condition {\rm BG}.
The terms indexed by ordered pairs in $F\times F$ cancel. Therefore,
\[
c(F) =
\sum_{\substack{x\in\Gamma\setminus F,\ y\in F\\
d_\Gamma(x,y)\le r}}
b(x,y)
-
\sum_{\substack{x\in F,\ y\in\Gamma\setminus F\\
d_\Gamma(x,y)\le r}}
b(x,y).
\]
Consequently,
\begin{align*}
|c(F)|
&\le
\sum_{\substack{x\in\Gamma\setminus F,\ y\in F\\
d_\Gamma(x,y)\le r}}
|b(x,y)|
+
\sum_{\substack{x\in F,\ y\in\Gamma\setminus F\\
d_\Gamma(x,y)\le r}}
|b(x,y)|\\
&\le
2M\Capa^{\mu_\Gamma}_r(F).
\end{align*}
Thus, condition~(2) holds.

Conversely, suppose that condition~(2) holds. Let $G_r = (\Gamma,E_r)$
be the undirected graph defined by
\[
E_r := \{\,\{x,y\}\mid x\ne y,\ d_\Gamma(x,y)\le r\,\}.
\]
Condition {\rm BG} ensures that $G_r$ is locally finite.
Fix an orientation of every edge $e\in E_r$.
Define $\kappa : E_r \to [0,\infty)$ by
\[
\kappa(e) := C\sqrt{\mu_\Gamma(e^-)\mu_\Gamma(e^+)}.
\]
Set $a(x):=c(x)$ for $x\in\Gamma$.
For every finite set $F\subset\Gamma$,
\[
\sum_{e\in\delta_{G_r}F}\kappa(e)
=
C\Capa^{\mu_\Gamma}_r(F).
\]
Hence the assumed estimate is precisely the cut condition in
Lemma~\ref{lem:infinite-capacitated-flow}. It follows that there
exists a function $q : E_r \to \R$ such that
\[
|q(e)| \le C\sqrt{\mu_\Gamma(e^-)\mu_\Gamma(e^+)}
\qquad\text{and}\qquad
\divv q(x)=c(x)
\]
for every $e\in E_r$ and $x\in\Gamma$.
Define a boundedly finite signed measure $b$ on $\Gamma^2$ by
\[
b(e^-,e^+):=q(e),
\qquad
b(e^+,e^-):=0
\]
for every $e\in E_r$, and set
\[
b(x,y):=0
\]
for all remaining ordered pairs $(x,y)$.
Then $b(x,y)=0$ whenever $d_\Gamma(x,y)>r$, and
\[
|b(x,y)|
\le
C\sqrt{\mu_\Gamma(x)\mu_\Gamma(y)}
=
C\mu_{\Gamma^2}(x,y).
\]
Since every bounded set in $\Gamma^2$ is finite, $b$ is a boundedly finite signed measure.
Thus, $b\in C^{(\infty)}_1(\Gamma)$.
For every $x\in\Gamma$,
\begin{align*}
\partial b(x)
&= \sum_{y\in\Gamma}b(y,x) - \sum_{y\in\Gamma}b(x,y)
= \sum_{\substack{e\in E_r\\e^+=x}}q(e) -
\sum_{\substack{e\in E_r\\e^-=x}}q(e)\\
&= \divv q(x) = c(x).
\end{align*}
Therefore, $\partial b=c$.
\end{proof}

\begin{rem}
Condition {\rm BR} is not used in Theorem~\ref{thm:bdy-cap}.
Thus, under condition {\rm BG} alone, the theorem gives a criterion for the existence of $b\in C^{(\infty)}_1(\Gamma)$ satisfying
\[
\partial b=c.
\]
However, this statement cannot in general be interpreted as $[c]=0$ in weighted $\ell^\infty$ homology.  Indeed, condition {\rm BG} alone does not guarantee that $\partial C^{(\infty)}_1(\Gamma) \subset C^{(\infty)}_0(\Gamma)$, and hence $\{(C^{(\infty)}_n(\Gamma),\partial)\}_{n\in\Z}$ need not form a chain complex. The following example illustrates this point.

Let $\Gamma=\mathbb Z$ equipped with the Euclidean metric,
and define a measure $\mu_\Gamma$ on $\Gamma$ by
\[
\mu_\Gamma(2k) := 1,
\qquad
\mu_\Gamma(2k+1) := 4^{-|k|-1},
\qquad k\in\mathbb Z.
\]
Then $(\Gamma,\mu_\Gamma)$ satisfies condition {\rm BG}, but not
condition {\rm BR}. Define
\[
b(2k,2k+1)
=
\sqrt{\mu_\Gamma(2k)\mu_\Gamma(2k+1)}
=
2^{-|k|-1},
\]
and let $b(x,y)=0$ for all other ordered pairs $(x,y)$.
Then $b\in C^{(\infty)}_1(\Gamma)$.
Moreover,
\[
\partial b(2k+1)=2^{-|k|-1},
\]
and hence
\[
\frac{|\partial b(2k+1)|}
{\mu_\Gamma(2k+1)}
=
2^{|k|+1}
\longrightarrow\infty
\qquad \text{as}\ |k|\to\infty.
\]
Therefore, $\partial b\notin C^{(\infty)}_0(\Gamma)$.
\end{rem}

\begin{proof}[Proof of the Boundary Criterion Theorem]
Fix $r>0$. By condition {\rm BR}, there exists $L_r\ge1$ such that
\[
L_r^{-1}\mu_\Gamma(y)
\le \mu_\Gamma(x)
\le L_r\mu_\Gamma(y)
\]
whenever $d_\Gamma(x,y)\le r$.
It follows that
\begin{equation}
\label{eq:edge-weight-comparison}
L_r^{-1/2}\mu_\Gamma(x)
\le
\sqrt{\mu_\Gamma(x)\mu_\Gamma(y)}
\le
L_r^{1/2}\mu_\Gamma(x)
\end{equation}
whenever $d_\Gamma(x,y)\le r$.
The same inequalities hold with $x$ and $y$ interchanged.
By condition {\rm BG},
\[
N_r := \sup_{y\in\Gamma}\#B_r(y) < \infty.
\]

Let $F \subset \Gamma$ be a finite set.
For every $x\in (\partial_r F) \cap F$, there exists at least one $y\in F^c$
such that $d_\Gamma(x,y)\le r$.
Choosing one such $y$ for each $x$ and using the first inequality in
\eqref{eq:edge-weight-comparison}, we obtain
\[
\Capa^{\mu_\Gamma}_r(F) \ge L_r^{-1/2}\mu_\Gamma((\partial_r F) \cap F).
\]
In the same way,
\[
\Capa^{\mu_\Gamma}_r(F) \ge L_r^{-1/2}\mu_\Gamma((\partial_r F) \cap F^c).
\]
Combining these two inequalities yields
\[
\Capa^{\mu_\Gamma}_r(F) \ge \frac12 L_r^{-1/2}\mu_\Gamma(\partial_r F).
\]

On the other hand, for each $x \in (\partial_r F) \cap F$, there are at most
$N_r$ points $y \in F^c$ satisfying $d_\Gamma(x,y)\le r$.
The second inequality in \eqref{eq:edge-weight-comparison} therefore
gives
\[
\Capa^{\mu_\Gamma}_r(F)
\le N_rL_r^{1/2}\mu_\Gamma((\partial_r F) \cap F).
\]
In the same way,
\[
\Capa^{\mu_\Gamma}_r(F)
\le N_rL_r^{1/2}\mu_\Gamma((\partial_r F) \cap F^c).
\]
Combining these two inequalities yields
\[
\Capa^{\mu_\Gamma}_r(F)
\le \frac12 N_rL_r^{1/2}\mu_\Gamma(\partial_r F).
\]
The assertion now follows from Theorem~\ref{thm:bdy-cap}.
\end{proof}

\section{Applications} \label{sec:app}

\subsection{Weighted amenability and weighted $\ell^\infty$ homology}
We first recall the definition of weighted (non-)amenability.

\begin{defn}[Weighted amenability]
Let $\Gamma$ be a BGR discrete mm-space.
We say that $\Gamma$ is \emph{weighted non-amenable} if there exist constants $r, C > 0$ such that
\[
\mu_\Gamma(F) \le C \mu_\Gamma(\partial_rF)
\]
for every finite set $F \subset \Gamma$.
$\Gamma$ is \emph{weighted amenable} if it is not weighted non-amenable.
\end{defn}

The following corollary is proved in our previous paper \cite{OS:cgmm}
as one of the main results.
This is also obtained as a consequence of the Boundary Criterion Theorem.

\begin{cor}[\cite{OS:cgmm}] \label{thm:ame}
Let $\Gamma$ be a BGR discrete mm-space.
Then the following are equivalent.
\begin{enumerate}
\item
$H^{(\infty)}_0(\Gamma) = 0$.
\item
$[\mu_\Gamma] = 0$ in $H^{(\infty)}_0(\Gamma)$.
\item
There exists a Ponzi scheme on $\Gamma$, i.e., $\psi \in C^{(\infty)}_1(\Gamma)$ such that $\psi \ge 0$ and $\partial\psi \ge C\mu_\Gamma$ for a constant $C > 0$.
\item
$\Gamma$ is weighted non-amenable.
\end{enumerate}
\end{cor}

\begin{proof}
(1)$\implies$(2) is clear.

(2)$\implies$(3) is easy to prove (see \cite{OS:cgmm}*{Lemma 7.4}).

We prove (3)$\implies$(4).
Assume that there exists a Ponzi scheme $\psi$ on $\Gamma$.
Since $[\partial\psi] = 0$ in $H^{(\infty)}_0(\Gamma)$,
the Boundary Criterion Theorem implies
that there exist $r, C' > 0$ such that $|\partial\psi(F)| \le C' \mu_\Gamma(\partial_rF)$
for every finite set $F \subset \Gamma$.
Since $\partial\psi \ge C \mu_\Gamma$, we have
$\mu_\Gamma(F) \le C' C^{-1} \mu_\Gamma(\partial_rF)$,
which implies that $\Gamma$ is weighted non-amenable.

We prove (4)$\implies$(1).
Assume that $\Gamma$ is weighted non-amenable.
There exist $r, C > 0$ such that $\mu_\Gamma(F) \le C \mu_\Gamma(\partial_rF)$
for every finite set $F \subset \Gamma$.
For any $c \in C^{(\infty)}_0(\Gamma)$, 
we have $|c| \le M \mu_\Gamma$, where
\[
M := \left\|\dfrac{dc}{d\mu_\Gamma}\right\|_\infty.
\]
Therefore,
$|c(F)| \le M \mu_\Gamma(F) \le C M \mu_\Gamma(\partial_rF)$ for every finite set $F \subset \Gamma$.  By the Boundary Criterion Theorem,
we obtain $[c] = 0$ in $H^{(\infty)}_0(\Gamma)$.
Hence $H^{(\infty)}_0(\Gamma) = 0$.
\end{proof}

\subsection{Controlled coarse homology}

\begin{defn}[Control function]
 A function $\rho : [0,\infty) \to (0,\infty)$ is called a \emph{control function} if $\log\circ\rho$ is bornologous, i.e., for every $r > 0$ there exists $R = R(r) > 0$ such that
\[
|s-t| \le r \implies |\log\rho(s) - \log\rho(t)| \le R.
\]
\end{defn}

Note that $\rho$ is a control function if and only if $\log\circ\rho$ is 
large-scale Lipschitz, i.e., there exist constants $A, B > 0$ such that
\[
| \log\rho(s) - \log\rho(t) | \le A |s-t| + B
\]
for every $s,t \ge 0$.

\begin{defn}[$\mu_\Gamma^\rho$, $\Gamma^\rho$]
Let $\Gamma$ be a BGR discrete mm-space and $\rho : [0,\infty) \to (0,\infty)$ a control function.  Define a measure $\mu_\Gamma^\rho$ on $\Gamma$ by
\[
d\mu_\Gamma^\rho(x) := \rho(d_\Gamma(x,o)) d\mu_\Gamma(x),
\]
where $o \in \Gamma$ is a fixed point,
and define $\Gamma^\rho := (\Gamma,d_\Gamma,\mu_\Gamma^\rho)$.
\end{defn}

\begin{prop} \label{prop:Gamma-rho}
$\Gamma^\rho$ is a BGR discrete mm-space.
\end{prop}

\begin{proof}
Since the metric on $\Gamma^\rho$ is the same as that on $\Gamma$,
condition BG of the underlying metric space is unchanged.
Since $\rho$ is bounded on every bounded interval, $\mu_\Gamma^\rho$ is boundedly finite and has full support.
It therefore remains to verify condition BR for the measure $\mu_\Gamma^\rho$.

Fix $r>0$. Since $\Gamma$ is BGR, there exists a constant
$C_r\geq 1$ such that
\[
C_r^{-1}
\leq
\frac{\mu_\Gamma(x)}{\mu_\Gamma(y)}
\leq
C_r
\]
whenever $x,y\in\Gamma$ satisfy $d_\Gamma(x,y)\leq r$.

Since $\log\circ\rho$ is bornologous, there exists a constant
$R_r>0$ such that
\[
|s-t|\leq r
\quad\Longrightarrow\quad
\bigl|\log\rho(s)-\log\rho(t)\bigr|
\leq R_r
\]
for all $s,t\geq 0$. If $d_\Gamma(x,y)\leq r$, then the triangle
inequality gives
\[
\bigl|
d_\Gamma(x,o)-d_\Gamma(y,o)
\bigr|
\leq d_\Gamma(x,y)
\leq r.
\]
Consequently,
\[
\left|
\log\rho\bigl(d_\Gamma(x,o)\bigr)
-
\log\rho\bigl(d_\Gamma(y,o)\bigr)
\right|
\leq R_r,
\]
and hence
\[
e^{-R_r}
\leq
\frac{\rho\bigl(d_\Gamma(x,o)\bigr)}
{\rho\bigl(d_\Gamma(y,o)\bigr)}
\leq
e^{R_r}.
\]
It follows that
\begin{align*}
\frac{\mu_\Gamma^\rho(x)}
{\mu_\Gamma^\rho(y)}
&=
\frac{\rho\bigl(d_\Gamma(x,o)\bigr)}
{\rho\bigl(d_\Gamma(y,o)\bigr)}
\frac{\mu_\Gamma(x)}
{\mu_\Gamma(y)},
\end{align*}
and therefore
\[
(e^{R_r}C_r)^{-1}
\leq
\frac{\mu_\Gamma^\rho(x)}
{\mu_\Gamma^\rho(y)}
\leq
e^{R_r}C_r.
\]
Thus $\mu_\Gamma^\rho$ satisfies condition BR.
\end{proof}

\begin{rem}
The assumption that $\log\circ\rho$ is bornologous is essentially
optimal, in the following uniform large-scale sense. Suppose that
$\log\circ\rho$ is not bornologous at infinity, i.e., there exist
$r>0$ and sequences $s_n,t_n\to\infty$ such that $|s_n-t_n| \le r$ and
\[
|\log\rho(s_n)-\log\rho(t_n)|\longrightarrow\infty.
\]
Passing to a subsequence, we may assume that the sets
$\{s_n,t_n\}$ are mutually far apart. Consider
\[
\Gamma:=\{0\}\cup\{s_n,t_n\mid n\ge1\}\subset[0,\infty)
\]
with the induced metric and the counting measure, and take $o=0$.
Then $\Gamma$ is a BGR discrete mm-space. On the other hand,
\[
\frac{\mu_\Gamma^\rho(s_n)}
     {\mu_\Gamma^\rho(t_n)}
=
\frac{\rho(s_n)}{\rho(t_n)}.
\]
Since $d_\Gamma(s_n,t_n)\le r$ while these ratios, or their
reciprocals, are unbounded, $\Gamma^\rho$ does not satisfy condition
{\rm BR}.

Thus, up to the behavior of $\rho$ on bounded intervals, the
bornologousness of $\log\circ\rho$ is necessary if radial reweighting
is required to preserve the BGR property for every BGR discrete
mm-space.
\end{rem}

By Proposition \ref{prop:Gamma-rho}, we are able to consider
weighted $\ell^\infty$ homology $H^{(\infty)}_n(\Gamma^\rho)$.
When $\mu_\Gamma$ is the counting measure, this construction extends
the controlled coarse homology of Nowak and \v{S}pakula
\cite{NS:cont}. For control functions satisfying the assumptions of
\cite{NS:cont}, the two homology theories are naturally identified.

The following corollary extends \cite{NS:cont}*{Theorem 4.2}. Nowak and \v{S}pakula considered quasi-geodesic discrete metric spaces satisfying condition BG and equipped with the counting measure and a nondecreasing control function satisfying conditions {\rm (f1)} and {\rm (f2)} of \cite{NS:cont}.

\begin{cor}
Let $\Gamma$ be a BGR discrete mm-space and let $\rho : [0,\infty) \to (0,\infty)$ be a control function such that $\inf\rho > 0$.
Then $\mu_\Gamma$ belongs to $C^{(\infty)}_0(\Gamma^\rho)$.
Moreover, the following are equivalent.
\begin{enumerate}
\item
$[\mu_\Gamma]=0$ in $H^{(\infty)}_0(\Gamma^\rho)$.
\item
There exist constants $r,C>0$ such that
\[
\mu_\Gamma(F) \le C \mu_\Gamma^\rho(\partial_r F)
\]
for every finite set $F\subset\Gamma$.
\end{enumerate}
\end{cor}

\begin{proof}
Since $\inf\rho > 0$, we see that $\mu_\Gamma\in C^{(\infty)}_0(\Gamma^\rho)$.
The rest is a direct consequence of the Boundary Criterion Theorem.
\end{proof}


\end{document}